\documentclass[11pt]{article}
\usepackage[a4paper,margin=2.3cm]{geometry}
\usepackage{amsmath,amssymb,amsthm,mathtools}
\usepackage{microtype}
\usepackage{xcolor}
\usepackage[colorlinks=true,linkcolor=blue!45!black,citecolor=blue!45!black,urlcolor=blue!45!black]{hyperref}
\usepackage[capitalise,noabbrev]{cleveref}
\usepackage{thmtools,thm-restate}

\newtheorem{theorem}{Theorem}[section]
\newtheorem{lemma}[theorem]{Lemma}

\newtheorem{conjecture}[theorem]{Conjecture}
\newtheorem{problem}[theorem]{Problem}
\theoremstyle{remark}

\newcommand{\B}{\mathcal B}
\newcommand{\Prob}{\mathbb P}

\title{\vspace{-0.9cm}Ramsey Numbers of Sparse Graphs: The Power of Many Cliques}
\author{Nemanja Dragani\'c\thanks{Bocconi University, Milan, Italy.
Email: \texttt{nemanja.draganic@unibocconi.it}.
Research supported in part by the Javotte Bocconi Institute.}
\and
Benny Sudakov\thanks{Department of Mathematics, ETH Z\"urich, Switzerland.
Email: \texttt{benjamin.sudakov@math.ethz.ch}.
Research supported in part by SNSF grant 200021-228014.}}
\date{}

\begin{document}
\maketitle

\begin{abstract}
We develop an elementary and powerful method for embedding sparse
graphs. It shows that a graph containing many cliques
of order $4\Delta$ contains every graph on $n$ vertices with maximum
degree $\Delta$. Using it, we resolve several longstanding problems in Ramsey theory. 
We prove that the $k$-colour Ramsey number of every graph with $n$
vertices and maximum degree $\Delta$ is at most $2^{c_k\Delta}n$.
This completes a long line of research initiated by Burr and Erd\H{o}s
in the 1970s and confirms a conjecture of Conlon, Fox and Sudakov.
We also prove that the $k$-colour Ramsey number of every graph with
$m$ edges and no isolated vertices is at most $2^{c_k\sqrt m}$,
resolving the multicolour extension of a conjecture of Erd\H{o}s
from the 1980s. Both bounds are best possible up to the constants
in the exponents. 

We also develop an induced version of the method, giving a very short proof of the exponential bound for induced Ramsey numbers. In every $k$-edge-colouring of a sufficiently quasirandom graph of density $1/2$, one colour contains induced copies of all $n$-vertex graphs. This yields an explicit construction of order $2^{O_k(n)}$. With little additional work, our original embedding argument resolves several further problems concerning off-diagonal Ramsey numbers,
Ramsey numbers of hypergraphs with bounded degree, Ramsey multiplicity
and unbalanced colourings.
\end{abstract}

\section{Introduction}

Nearly a century ago, Ramsey~\cite{Ram} proved that for every graph $H$
there is an integer $N$ such that every colouring of the edges of the
complete graph $K_N$ with two colours contains a monochromatic copy of $H$.
The smallest such $N$ is called the \emph{Ramsey number} $r(H)$. More generally,
for $k\ge 2$ we write $r_k(H)$ for the smallest $N$ such that every
colouring of the edges of $K_N$ with $k$ colours contains a monochromatic
copy of $H$, so that $r(H)=r_2(H)$. Estimating these numbers is one of the central
problems of combinatorics, and it is notoriously difficult. For complete
graphs, classical results of Erd\H{o}s and Szekeres~\cite{ES} and of
Erd\H{o}s~\cite{Erd47} show that $2^{n/2}\le r(K_n)\le 4^{n}$, and in spite
of recent breakthroughs~\cite{CGMS,GNNW} we still are very far from knowing the correct
base of the exponent.

\subsection{Graphs of bounded degree}
After the complete graphs, the next most classical topic in graph Ramsey theory concerns the Ramsey numbers of sparse graphs, i.e., graphs with
certain constraints on the degrees of the vertices. One naturally expects that 
such graphs have much smaller Ramsey numbers than cliques.
The systematic study of this problem was initiated
more than fifty years ago by Burr and Erd\H{o}s~\cite{BE}. They conjectured that graphs of bounded degree have linear Ramsey numbers. More precisely,  for every $\Delta$ there is a constant
$c(\Delta)$ such that $r(H)\le c(\Delta)\,n$ for every graph $H$ with $n$
vertices and maximum degree $\Delta$. This was proved in 1983 by Chv\'atal,
R\"odl, Szemer\'edi and Trotter~\cite{CRST}, in one of the earliest
applications of Szemer\'edi's regularity lemma~\cite{Sz}.

The first proof gave a bound on $c(\Delta)$ which is tower type, and the question of
how fast $c(\Delta)$ really grows has attracted a lot of attention since
then. Eaton~\cite{Eaton} used a variant of the regularity lemma to show
that $c(\Delta)\le 2^{2^{c\Delta}}$. Graham, R\"odl and
Ruci\'nski~\cite{GRR1} found the first proof that avoids the regularity
lemma altogether and obtained $c(\Delta)\le 2^{c\Delta\log^2\Delta}$.
In~\cite{GRR2} they also showed that this is not far from the optimum. There
is a constant $c'>0$ such that for every $\Delta$ and every sufficiently
large $n$ there is a bipartite graph $H$ with $n$ vertices and maximum
degree $\Delta$ such that $r(H)\ge 2^{c'\Delta}\,n$. For bipartite graphs
this lower bound was matched by Conlon~\cite{Con} and, independently, by
Fox and Sudakov~\cite{FS}, who proved that $r(H)\le 2^{c\Delta}\,n$
whenever $H$ is bipartite. For general graphs the best known bound,
$c(\Delta)\le 2^{c\Delta\log\Delta}$, was obtained by Conlon, Fox and
Sudakov~\cite{CFS12}, who conjectured that the logarithmic factor in the exponent
is unnecessary. This would be best possible up to a constant
in the exponent for both sparse and dense graphs, including
complete graphs. 

\begin{conjecture}[{\cite[Conjecture~2.13]{CFSsurvey}}]\label{conj:degree}
There is a constant $c$ such that every graph $H$ with $n$ vertices and
maximum degree $\Delta$ satisfies $r(H)\le 2^{c\Delta}\,n$.
\end{conjecture}

We prove this conjecture for an arbitrary number of
colours. Moreover, we show that there is a single colour that contains all graphs
in question simultaneously. 

\begin{theorem}\label{thm:degree}
Let $k\ge 2$, $\Delta\ge 1$ and $n\ge 1$ be integers, and let
$R=r_k(K_{4\Delta})$. In every $k$-colouring of $K_N$ with
$N\ge kR^2n$, one colour contains every graph on at most $n$ vertices
with maximum degree at most $\Delta$. In particular, each such graph
$H$ satisfies $r_k(H) \le k^{8k\Delta}\,n$, giving for two colours $r(H)\le 2^{16\Delta}\,n$.
\end{theorem}

\noindent
Together with the lower bound of Graham, R\"odl and Ruci\'nski,
this determines the optimal dependence on $\Delta$ up to the constant
in the exponent, completing a long line of research initiated by
Burr and Erd\H{o}s in the 1970s.

For three or more colours, the improvement obtained in \cref{thm:degree} over the known results is even more substantial. The earlier two-colour bounds rely heavily
on the fact that if the edges between two vertex sets are sparse
in one colour, they are dense in the other. Indeed, Conlon, Fox
and Sudakov~\cite{CFS12} stressed that their approach was
``highly specific to the 2-color case''. Although the method of
Graham, R\"odl and Ruci\'nski extends to more colours, the resulting
bounds are much weaker~\cite{CFSsurvey}. The best previous bound,
obtained by Fox and Sudakov~\cite{FS} using dependent random choice,
was
\[
r_k(H)\le k^{2k\Delta\chi(H)}n,
\]
which gives a quadratic dependence on $\Delta$ in the exponent.
Conlon, Fox and Sudakov conjectured that an almost linear exponent
should be possible for three colours~\cite[Conjecture~2.17]{CFSsurvey}.
Our theorem proves the stronger bound with a linear exponent for
every fixed number of colours.

The dependence on the number of colours is also essentially best
possible. A standard product colouring shows that
$r_k(K_{\Delta+1})\ge 2^{\Omega(k\Delta)}$ for $\Delta\ge2$.
Moreover, a recent result resolving a longstanding problem of
Erd\H{o}s establishes that $r_k(K_3)=k^{\Theta(k)}$~\cite{OAI}.
Thus, both the linear dependence on $\Delta$ and the factor
$\log k$ in the exponent of our bound are necessary.
Determining the correct dependence when $k$ and $\Delta$ grow
together remains open and is closely related to the corresponding
problem for complete graphs.

\subsection{Graphs with a given number of edges}
Another natural problem on Ramsey numbers of general graphs was posed in
1973 by Erd\H{o}s and Graham. Among all graphs with $m$ edges and no isolated vertices, they wanted to find the graph $G$ with maximum Ramsey number. Since the results we have mentioned so far clearly show that sparse
graphs have slowly growing Ramsey numbers, one would probably like to make such a graph $G$ as
dense as possible. Erd\H{o}s and Graham~\cite{EG} conjectured that among all graphs
with $m=\binom n2$ edges and no isolated vertices, the complete graph
$K_n$ has the largest Ramsey number. As this conjecture seemed out
of reach, Erd\H{o}s~\cite{Erd84} proposed the weaker conjecture that
$r(H)\le 2^{c\sqrt m}$ for every graph $H$ with $m$ edges and no
isolated vertices. Alon, Krivelevich and Sudakov~\cite{AKS} proved
this for bipartite graphs and showed $r(H)\le 2^{c\sqrt m\log m}$
in general. The conjecture was eventually proved by Sudakov~\cite{Sud}.
However, his proof is specific to two colours, and the multicolour
extension remained a major open problem, highlighted in the survey
of Conlon, Fox and Sudakov~\cite{CFSsurvey}.

\begin{problem}[{\cite[Problem~2.20]{CFSsurvey}}]\label{prob:edges}
Show that for every $k\ge 3$ there is a constant $c_k$ such that
$r_k(H)\le 2^{c_k\sqrt m}$ for every graph $H$ with $m$ edges and no
isolated vertices.
\end{problem}

The best previous bound, due to Johst and Person~\cite{JP}, was
$r_k(H)\le k^{6km^{2/3}}$. Our method completely resolves this problem. Moreover,
for two colours, it also gives a new, simpler proof of Sudakov's theorem.

\begin{theorem}\label{thm:edges}
Let $k\ge 2$ and $m\ge 1$ be integers. In every $k$-colouring of $K_N$
with $N\ge k^{16k\sqrt m}$, one colour contains every graph with at most
$m$ edges and no isolated vertices. In particular,
$r_k(H)\le k^{16k\sqrt m}$ for every such graph $H$.
\end{theorem}

\noindent
The lower bounds for complete graphs discussed above show that this
result is best possible up to a constant factor, which depends on $k$, in the
exponent. 

\subsection{Off-diagonal Ramsey numbers}

For graphs $H$ and $F$, let $r(H,F)$ be the smallest $N$ such that every
red-blue colouring of $K_N$ contains a red copy of $H$ or a blue copy of
$F$. One of the central problems in off-diagonal Ramsey theory is to
estimate $r(H,K_m)$ for a fixed graph $H$ and large $m$. Equivalently,
$r(H,K_m)$ is the smallest $N$ such that every $H$-free graph on $N$
vertices has an independent set of size $m$.

For $H=K_s$, Erd\H{o}s and Szekeres~\cite{ES} proved that
\[
  r(K_s,K_m)\le\binom{s+m-2}{s-1}\le m^{s-1}.
\]
For a long time the best general lower bound, due to Spencer~\cite{Sp},
was $m^{(s+1)/2-o(1)}$. For $s=3$, the correct order of magnitude, $m^2/\log m$, was established
by Ajtai, Koml\'os and Szemer\'edi~\cite{AKSz} and Kim~\cite{Kim}.
For $s=4$, the exponent $s-1$ was determined in the remarkable work of Mattheus and
Verstra\"ete~\cite{MV}. Very recently, in a major breakthrough,
Brada\v{c}~\cite{Bra} settled the general problem by proving that
$r(K_s,K_m)=m^{s-1+o(1)}$ for every fixed $s\ge3$.

This determines the growth rate of $r(H,K_m)$ for complete graphs. What can
be said for general $H$? Since the exponent of $m$ for $K_s$ equals its maximum
degree $s-1$, one might expect the maximum degree to control the
exponent in general. Using dependent
random choice, Alon, Krivelevich and Sudakov~\cite{AKS} proved that $r(H,K_m)\le m^{O(\Delta^2)}$ for every fixed
graph $H$ of maximum degree $\Delta$. They conjectured that a
linear in $\Delta$ exponent should suffice. We completely resolve their conjecture. 

\begin{theorem}\label{thm:offdiag}
Let $H$ be a graph with $n$ vertices and maximum degree at most
$\Delta\ge1$, and let $F$ be any graph.
Then $r(H,F)\le 2n\,r(K_{4\Delta},F)^2.$
In particular, $r(H,K_m)\le 2n\,m^{8\Delta-2}$ for every $m\ge2$.

\end{theorem}

\noindent
By the above-mentioned result of Brada\v{c}, the exponent of $m$ is
best possible up to a constant factor, already for $H=K_{\Delta+1}$.

\subsection{The embedding idea}\label{sec:about}
Previous approaches to Ramsey problems for sparse graphs
usually proceed by finding a highly structured monochromatic subgraph
with strong density properties. For our argument, it is enough that the
host graph contains sufficiently many cliques. The idea of using clique
counts to embed graphs of bounded degree was discussed several years
ago by the second author with Peter Allen, Julia B\"ottcher and Jozef
Skokan. The dependent random choice argument considered at the time
required cliques of order quadratic in $\Delta$ and did not improve the
known Ramsey bounds. The following theorem shows that cliques of order
linear in $\Delta$ suffice.

\begin{restatable}{theorem}{thmcliques}\label{thm:cliques}\emph{(Key Theorem)}
Let $G$ be a graph on $N$ vertices and let $n,\Delta\ge1$ be integers. If
$G$ contains at least $2\,n^{2\Delta}N^{2\Delta}$ cliques of order
$4\Delta$, then it contains every graph on at most $n$ vertices with
maximum degree at most $\Delta$.
\end{restatable}

The theorem also gives our Ramsey bound for bounded-degree graphs.
Indeed, let $R=r_k(K_{4\Delta})$. Every set of $R$ vertices contains a
monochromatic $4\Delta$-clique, so double counting shows that some colour contains at
least
\[
   \frac1k\left(\frac NR\right)^{4\Delta}
\]
such cliques. If $N\ge kR^2n$, this is at least
$2n^{2\Delta}N^{2\Delta}$, and the theorem applies. The colouring is
used only to find the cliques; the embedding itself is purely
graph-theoretic.

We now sketch the embedding argument. Fix an ordered clique
$W=(w_1,\ldots,w_{4\Delta})$ in $G$. We embed $H$ in $4\Delta$ rounds.
In round $i$, the candidates for an unembedded vertex $v$ are the
common neighbours of the images of its already embedded neighbours
and of the vertices $w_{i+1},\ldots,w_{4\Delta}$. We call $v$ active if it has at
least $2n$ candidates, and embed a maximal independent set of active
vertices. We need two observations. First, by maximality, whenever an
active vertex is not embedded, one of its neighbours is. Second,
independence ensures that the candidate sets of the vertices selected
for embedding remain valid throughout the round. Consequently, a vertex
that is never embedded can be active in at most $\Delta$ rounds, and hence
has fewer than $2n$ candidates in at least $3\Delta$ rounds.

The clique $W$ makes these unsuccessful rounds useful. In round $i$,
the vertex $w_i$ belongs to every candidate set, since all earlier
images are adjacent to $w_i$ and the later vertices form a clique.
Thus, if $v$ is never embedded, $w_i$ lies in a candidate set of size
less than $2n$ for at least $3\Delta$ indices $i$. To count these
obstructions, fix a possible list $\mathbf y=(y_1,\ldots,y_\Delta)$ of
images of neighbours of $v$, in the order they were embedded and
extended to length $\Delta$ if necessary.
The key observation is that, once the list $\mathbf y$ and the later
clique vertices $w_{i+1},\ldots,w_{4\Delta}$ are fixed, there are fewer
than $2n$ possible choices for $w_i$ in such an unsuccessful round,
regardless of how many neighbours of $v$ have already been embedded.
Indeed, the candidate sets corresponding to the different prefixes of
$\mathbf y$ are nested, so the union of those of size less than $2n$
also has size less than $2n$.
Counting ordered cliques backwards, we thus have a factor of $2n$
instead of $N$ at each of at least $3\Delta$ indices. Summing over the
choices of these indices, we obtain at most
\[
   \binom{4\Delta}{\Delta}(2n)^{3\Delta}N^\Delta
\]
ordered cliques for which this obstruction occurs for a fixed list
$\mathbf y$. If $G$ contains sufficiently many cliques, summing over
the $N^\Delta$ possible lists and averaging shows that some ordered
clique has few lists exhibiting this obstruction. As we show in
Section~2, this allows us to choose the images so that no unembedded
vertex ever has a list all of whose completions exhibit the
obstruction, and hence the embedding succeeds.

Our approach can also be used to find \emph{induced} copies
of graphs. Recall that a copy of $H$ in $G$ is induced if
two vertices of the copy are adjacent in $G$ if and only if
the corresponding vertices are adjacent in $H$. More generally,
given a subgraph $R$ of $G$, we would like to find an induced
copy of $H$ in $G$ all of whose edges belong to $R$.

We show that this is possible whenever $G$ is sufficiently
pseudorandom and $R$ contains many cliques. Pseudorandom graphs
play a central role in modern combinatorics and have numerous
applications (see, e.g., the survey of Krivelevich and
Sudakov~\cite{KS}). Here we use the following notion of
pseudorandomness.
For $\beta>0$, we say that a graph $G$ is
\emph{$(1/2,\beta)$-jumbled} if for all $X,Y\subseteq V(G)$,
\[
   \left|e_G(X,Y)-\frac12|X|\,|Y|\right|
   \le \beta\sqrt{|X|\,|Y|},
\]
where $e_G(X,Y)$ counts ordered pairs $(x,y)\in X\times Y$
with $xy\in E(G)$.
The following is an induced analogue of \cref{thm:cliques}.

\begin{restatable}{theorem}{thminducedcliques}
\label{thm:inducedcliques}
Let $G$ be a $(1/2,\beta)$-jumbled graph on $N$ vertices
and let $n\ge1$ be an integer. If a spanning subgraph $R$ of
$G$ contains at least $(4\beta N)^n$ cliques of order $2n$,
then every $n$-vertex graph $H$ appears in 
$G$  as an induced subgraph all of whose edges belong to $R$.
\end{restatable}

It is somewhat surprising that the presence of many cliques of size $2n$ helps to find an induced copy of a graph $H$. Indeed, a clique contains all the edges of $H$, but none of its nonedges. The idea is to start with many cliques and use jumbledness to punch holes in them, one at a time.

Suppose first that we want to find many
induced copies of $K_{2n}$ minus an edge, with all their edges
in $R$. Fix a clique of order $2n-2$ in $R$ and let $X$ be
its common neighbourhood in $R$. Every edge of $R[X]$ extends
this clique to a $K_{2n}$, while every nonedge of $G[X]$
extends it to a desired induced copy of $K_{2n}$ minus an edge.
By jumbledness, up to an error of order $\beta|X|$, there are
at least as many extensions of the second type as of the first.
Summing over all choices of the initial clique allows us to
compare the number of copies before and after punching the
first hole.

Having found many copies of a clique with one hole, we can
now use them to punch a second hole, and so on. At each step
the two endpoints of the edge we wish to delete may have
different sets of possible images, but jumbledness still
allows us to make the same comparison.

At this point one may wonder why, in order to embed an
$n$-vertex graph $H$, we started with cliques of order $2n$.
Why not simply start with many cliques of order $n$ and
successively punch holes corresponding to the nonedges of $H$?
The difficulty is that at each step we may lose some copies,
and by the time we have punched all the holes there may be
no copies left.

This is where the extra $n$ vertices of the clique come into
play. We think of the first $n$ vertices as the vertices of
$H$ and keep the remaining $n$ vertices as spares, never
deleting any edges incident to them. Suppose that in the
process of punching holes we lose many copies when deleting
an edge $uv$. The key observation is that, by jumbledness,
we must then have many copies of the current graph with
one of the two endpoints, say $u$, omitted. We can now take
one of the spare vertices and use it to play the role of $u$.
Since this vertex is adjacent to all the other vertices,
we may have filled in some of the holes we have already
punched, but we still have many copies of a supergraph of $H$,
with one fewer spare vertex.

We can therefore start punching holes again. Every unsuccessful
attempt to obtain an induced copy of $H$ costs us just one
spare vertex. As we show in \cref{sec:inducedembedding}, starting with
sufficiently many cliques, we can afford $n$ such attempts,
which is enough to guarantee that one of them succeeds.

\subsection{Induced Ramsey numbers}

The \emph{$k$-colour induced Ramsey number} $r_k^{\mathrm{ind}}(H)$ is the
smallest $N$ for which there is a graph $G$ on $N$ vertices such that
every $k$-colouring of $E(G)$ contains a monochromatic copy of $H$ which
is induced in $G$. The existence of these numbers was proved independently
in the 1970s by Deuber~\cite{Deu}, Erd\H{o}s, Hajnal and P\'osa~\cite{EHP}
and R\"odl~\cite{Rod}.

In 1975 Erd\H{o}s~\cite{Erd75} asked how large the induced Ramsey number
of an $n$-vertex graph can be. Although the upper bound he and Hajnal
obtained was doubly exponential, Erd\H{o}s~\cite{Erd84} conjectured
that every such graph $H$ satisfies $r_2^{\mathrm{ind}}(H)\le 2^{cn}$
for some absolute constant $c$. This would be best possible up to the
constant in the exponent, since $r_2^{\mathrm{ind}}(K_n)=r(K_n)$.
In 1998 Kohayakawa, Pr\"omel and R\"odl~\cite{KPR} proved the bound
$2^{O(n\log^2 n)}$. Using pseudorandom graphs, Fox and
Sudakov~\cite{FS08} gave another proof of this bound and Conlon, Fox
and Sudakov~\cite{CFS12} improved it to $2^{O(n\log n)}$.

In an impressive tour de force, Arag\~ao, Campos, Dahia, Filipe and
Marciano~\cite{ACDFM} settled the conjecture in 2025. In fact, they proved that
$r_k^{\mathrm{ind}}(H)\le k^{O(kn)}$ for every $k\ge2$.
More recently, Nenadov~\cite{Nen} proved the off-diagonal analogue for two colours, giving in particular a different and shorter proof of the conjecture.
Both proofs make essential use of the randomness of the host graph.
Arag\~ao et al.\ extend well-distributed families of monochromatic
induced copies one vertex at a time in $G(N,1/2)$, using a powerful
new hypergraph container theorem to obtain the estimates needed
for a union bound over the possible edge-coloured induced subgraphs.
Nenadov constructs his host recursively, joining selected pairs of
parts by random bipartite graphs, and combines dependent random choice
with an ingenious application of the Sauer--Shelah lemma.

This leaves the natural question of how much randomness is really
needed in the choice of the host graph. We show that the exponential
bound holds for \emph{every} sufficiently pseudorandom graph,
improving on the earlier result of Conlon, Fox and Sudakov~\cite{CFS12}.
Our short deterministic proof combines the idea behind \cref{thm:inducedcliques}
with a simple counting argument.

\begin{theorem}\label{thm:induced}
Let $k\ge2$ and $n\ge1$ be integers and let $G$ be a $(1/2,\beta)$-jumbled
graph on $N\ge (2k)^{4kn}\beta$ vertices. In every $k$-colouring of $E(G)$
there is a colour $i$ such that every graph on $n$ vertices has an induced
copy in $G$ with all its edges of colour $i$. In particular, every such
graph $H$ satisfies $r_k^{\mathrm{ind}}(H)\le k^{16kn}$.
\end{theorem}

\noindent
There are many explicit constructions of $(1/2,\beta)$-jumbled
graphs with $\beta=O(\sqrt N)$, perhaps the most familiar
example being the Paley graph (see, e.g.,~\cite{KS}).
In particular, for every $N$ one can explicitly construct
a $(1/2,\sqrt N)$-jumbled graph on $N$ vertices.
Taking $N=(2k)^{8kn}\le k^{16kn}$ gives the stated bound.

\subsection{Further applications of the method}

With little additional work, our embedding method resolves several other well-studied problems in Ramsey theory.

\subsubsection{Hypergraphs of bounded degree}
The bounded-degree Ramsey problem was also extensively studied for hypergraphs.
For a $3$-uniform hypergraph $H$, let $r_k(H)$ denote the smallest $N$
such that every $k$-colouring of the triples of an $N$-element set
contains a monochromatic copy of $H$. Here the degree of a vertex is
the number of edges containing it. Kostochka and R\"odl~\cite{KR}
showed that hypergraphs of bounded degree have Ramsey numbers of
order at most $n^{1+o(1)}$. The first linear bounds were subsequently
proved by Cooley, Fountoulakis, K\"uhn and Osthus~\cite{CFKO1,CFKO2}
and by Nagle, Olsen, R\"odl and Schacht~\cite{NORS}. Their proofs used
hypergraph regularity and gave Ackermann-type dependence on the maximum
degree. Conlon, Fox and Sudakov~\cite{CFS09} gave a much shorter proof
based on dependent random choice, obtaining for $3$-uniform hypergraphs
the bound $r_k(H)\le 2^{2^{O_k(\Delta\log\Delta)}}n$.

Recently, Brada\v{c}, Hunter and Sudakov~\cite{BHS} proved that for
four colours there are $3$-uniform hypergraphs with $n$ vertices and
maximum degree $\Delta$ whose Ramsey numbers are at least
$2^{2^{c\Delta}}n$. Their construction also gives tower-type lower
bounds for higher uniformities, matching the known upper bounds up to
constants at the top of the tower. For $3$-uniform hypergraphs, this
left a factor of $\log\Delta$ in the top exponent. We remove this factor.

\begin{theorem}\label{thm:hyper}
There is an absolute constant $C$ such that the following holds. Let
$k\ge2$ and let $H$ be a $3$-uniform hypergraph with $n$ vertices and
maximum degree at most $\Delta\ge1$. Then
\[
   r_k(H)\ \le\ k\,(\Delta+1)^{C\Delta}\,
          r_k\bigl(K^{(3)}_{8\Delta}\bigr)^2\,n
   \ \le\ 2^{2^{C_k\Delta}}\,n ,
\]
where $K^{(3)}_{8\Delta}$ is the complete $3$-uniform hypergraph on
$8\Delta$ vertices and $C_k$ depends only on $k$.
\end{theorem}

For $k\ge4$, this is best possible up to the constant in the top
exponent, by the lower bound of Brada\v{c}, Hunter and Sudakov.
The first inequality also shows that $r_k(H)$ is bounded by
$k(\Delta+1)^{O(\Delta)}n$ times the square of the Ramsey number
of a $3$-uniform clique.
Our arguments naturally extend to hypergraphs of higher uniformity,
giving a simpler proof of the corresponding result of
Conlon, Fox and Sudakov~\cite{CFS09}.

\subsubsection{Ramsey multiplicity}

Ramsey's theorem guarantees a monochromatic copy of a fixed graph
$H$ in every sufficiently large edge-coloured complete graph. How many
such copies must there be? For $k\ge2$, let $M_{H,k}(N)$ be the minimum
number of monochromatic labelled copies of $H$ over all $k$-colourings
of $K_N$. Writing $h=|V(H)|$, the \emph{Ramsey multiplicity constant} is
\[
   c_{H,k}=\lim_{N\to\infty}\frac{M_{H,k}(N)}{(N)_h},
   \qquad (N)_h=N(N-1)\cdots(N-h+1).
\]
A random colouring shows that $c_{H,k}\le k^{1-e(H)}$. Goodman proved
that this bound is sharp for triangles in two colours~\cite{Goodman}.
Erd\H{o}s~\cite{Erd62} conjectured that the same holds for all cliques, and Burr
and Rosta~\cite{BR80} extended this conjecture to arbitrary graphs.
Both conjectures were eventually disproved: Burr and Rosta's by
Sidorenko~\cite{CFSsurvey} and Erd\H{o}s's by Thomason~\cite{Tho89},
already for $K_4$.

A natural question is how small $c_{H,k}$ can be for a graph with $m$
edges. For two colours, Fox~\cite{Fox08} constructed graphs with $m$
edges for which $c_{H,2}\le 2^{-\Omega(m\log m)}$, and conjectured that
$c_{H,2}\ge 2^{-m^{1+o(1)}}$ for every such graph. Conlon, Fox and
Sudakov~\cite{CFS20} subsequently proved the general lower bound
$c_{H,2}\ge 2^{-O(m^{4/3}\log^2m)}$. In contrast, for every $k\ge3$
they constructed graphs with $m$ edges for which
$c_{H,k}\le 2^{-\Omega(m^{3/2})}$~\cite{CFSsurvey,CFS20}.
The two-colour lower bound shows that the Ramsey multiplicity problem
for three or more colours is genuinely different.
They conjectured that the exponent $3/2$ is optimal, namely that
$c_{H,k}\ge 2^{-m^{3/2+o(1)}}$ for every graph with $m$ edges and fixed
$k\ge3$. The best previous general lower bound,
$2^{-m^{5/3+o(1)}}$, followed from the result of Johst and
Person~\cite{JP}.

We prove the conjectured lower bound for \emph{every} graph with $m$
edges, matching the earlier construction up to a constant in the
exponent. Our method also gives many monochromatic labelled copies
of bounded-degree graphs, improving the earlier result of Fox and
Sudakov~\cite{FS}.

\begin{theorem}\label{thm:multiplicity}
Let $k\ge2$ and let $H$ be a graph with $n$ vertices and maximum degree at
most $\Delta\ge1$. If $N\ge k^{8k\Delta}n$, then every $k$-colouring of
$K_N$ contains at least $(k^{-8k\Delta}N)^n$ labelled copies of $H$ in one
colour. In particular, $c_{H,k}\ge k^{-8k\Delta n}$. Moreover, for every
graph $H$ with $m\ge1$ edges, we have $c_{H,k}\ge k^{-32k m^{3/2}}$. For
every fixed $k\ge3$ this is best possible up to a constant in the
exponent, that is,
\[
       \min_{e(H)=m}c_{H,k}=2^{-\Theta_k(m^{3/2})}.
\]
\end{theorem}

A random colouring shows that, for fixed $k$, the bound for $n$-vertex
graphs of maximum degree $\Delta$ is also best possible up to a constant
in the exponent whenever $e(H)=\Theta(\Delta n)$.

\subsubsection{Two graphs with given numbers of edges}

In the early 1980s, Erd\H{o}s and Harary asked how the off-diagonal
Ramsey number $r(H,F)$ depends on the numbers of edges in $H$ and $F$.
For a fixed clique $K_s$ with $s\ge3$, Sudakov~\cite{Sud07} proved that if $F$ has
$m$ edges and no isolated vertices, then $r(K_s,F)$ is at most of order
$m^{(s-1)/2}$, with a further logarithmic saving for $s>3$.
Since $K_s$ has $t=\binom{s}{2}$ edges, the exponent in this bound is of
order $\sqrt t$. Motivated by this and by Erd\H{o}s's conjecture on
Ramsey numbers of graphs with a given number of edges, Sudakov
conjectured that if $H$ has $t$ edges and $F$ has $m$ edges, with neither
graph having isolated vertices, then $r(H,F)\le m^{O(\sqrt t)}$ for fixed
$t$ and sufficiently large $m$. Complete graphs show that this would be
best possible up to a constant in the exponent. We prove the conjecture
in full, with a bound valid for all $t$ and $m$.

\begin{theorem}\label{thm:twoedges}
Let $H$ and $F$ be graphs without isolated vertices, with $t\ge1$ and
$m\ge1$ edges, respectively. Then
\[
        r(H,F)\ \le\ (2m)^{13\sqrt t}.
\]
\end{theorem}

\subsubsection{Unbalanced colourings}

In 1972, Erd\H{o}s and Szemer\'edi~\cite{ES72} showed that sufficiently
unbalanced two-colourings of the edges of complete graphs contain much larger
monochromatic cliques than one can guarantee in general. If one colour has at most $\varepsilon\binom N2$ edges, where
$1/N\le\varepsilon\le1/2$, their theorem gives a
monochromatic clique of order
\[
   \Omega\!\left(\frac{\log N}{\varepsilon\log(1/\varepsilon)}\right),
\]
compared with the usual guarantee of order $\log N$. Thus an
unbalanced colouring improves the exponent in the Ramsey bound for
cliques by a factor of order $\varepsilon\log(1/\varepsilon)$.

Wigderson~\cite{Wig24} asked whether a similar improvement is possible
for graphs other than cliques. We answer this question affirmatively for
graphs of bounded degree and for graphs with a given number of edges,
obtaining the same saving as in the Erd\H{o}s--Szemer\'edi theorem.

\begin{theorem}\label{thm:unbalanced}
There is an absolute constant $C$ such that, for $0<\varepsilon\le1/2$,
every two-colouring of $K_N$ in which one colour has density at most
$\varepsilon$ contains a monochromatic copy of any $n$-vertex graph $H$
of maximum degree at most $\Delta\ge1$, provided
\[
       N\ge Cn\,2^{C\varepsilon\log(1/\varepsilon)\Delta}.
\]
If instead $H$ has $m\ge1$ edges and no isolated vertices, it suffices that
$N\ge Cm\,2^{C\varepsilon\log(1/\varepsilon)\sqrt m}$.
\end{theorem}

The dependence on $\varepsilon$ is best possible, already for complete
graphs, as shown by Erd\H{o}s and Szemer\'edi. A multicolour version
also holds; see \cref{sec:unbalanced}.

\paragraph{Organisation.}
In \cref{sec:degree} we describe our embedding algorithm in detail and prove
\cref{thm:cliques,thm:inducedcliques}. \Cref{sec:apps} contains the proofs of all our other
results, one in each subsection, starting with \cref{thm:degree}. In
\cref{sec:DRC} we discuss the relation of our method to dependent
random choice. The final section of the paper contains some concluding remarks.

\paragraph{Notation.}
All graphs are finite and simple. A \emph{copy} of a graph $F$ in a graph
$G$ is a subgraph of $G$ isomorphic to $F$, not necessarily induced, and an
\emph{embedding} of $F$ into $G$ is an injective map from $V(F)$ to $V(G)$
which sends edges to edges. For a graph $G$, we write $N_G(v)$ for the
neighbourhood of a vertex $v$, and $N_G(S)$ (or $N_G(x_1,\ldots,x_s)$) for
the common neighbourhood of a set $S$ (or a list $x_1,\ldots,x_s$) of
vertices, that is, the set of vertices of $G$ adjacent to all of them; in
particular $N_G(\varnothing)=V(G)$. An \emph{ordered clique} in $G$ is a
sequence of distinct, pairwise adjacent vertices of $G$, and we say
$s$-clique for a clique of order $s$. Logarithms are to base $2$. The
constants implied by $O(\cdot)$, $\Omega(\cdot)$ and $\Theta(\cdot)$ are
absolute, unless a subscript indicates what they depend on.

\section{The power of many cliques}\label{sec:degree}

In this section we prove our two embedding theorems,
\cref{thm:cliques,thm:inducedcliques}. Their applications
to Ramsey theory are given in the next section.

\subsection{Counting backwards, embedding forwards}

In this subsection we prove \cref{thm:cliques}, which we restate for the convenience of
the reader.

\thmcliques*

The proof consists of two parts. We first show how to embed
any graph $H$ as in the theorem using a suitable ordered clique
in $G$. We then show by a simple counting argument that such a
clique exists. The key observation is that while the embedding
proceeds forwards through the clique, the counting can be done
backwards.

\subsubsection*{Embedding using an ordered clique}\label{sec:embed}
Let $G$ be a graph on $N\ge n$ vertices and fix an ordered clique
$W=(w_1,\ldots,w_{4\Delta})$ in $G$; we specify the choice of $W$ later, and for now only describe the general embedding framework.
Given a graph $H$ on at most
$n$ vertices with maximum degree at most $\Delta$, we try to embed $H$
into $G$ in rounds $1,\ldots,4\Delta$. For each unembedded vertex $v$ we
keep a list of the images of its embedded neighbours, in the order they were embedded. Each list has length at most $\Delta$.

At the beginning of round $i$, if the current list of an unembedded
vertex $v$ is $\mathbf x=(x_1,\ldots,x_s)$, we will allow the set of possible images (\emph{the candidate set}) to be the common neighbourhood
\[
       A_i(\mathbf x)=N_G(w_{i+1},\ldots,w_{4\Delta},x_1,\ldots,x_s).
\]
Call an unembedded vertex \emph{active} in round $i$ if its candidate
set has size at least $2n$. Choose a maximal independent set $I_i$ in
the subgraph of $H$ induced by the active vertices and embed its
members, one by one, into unused vertices of their respective candidate
sets. We shall specify the choice of images later.

Choosing a maximal independent set has two important consequences.
First, independence ensures that the candidate sets of vertices in
$I_i$, computed at the beginning of the round, remain unchanged
throughout the round. Second, maximality implies that, for every active vertex
$v$, either $v$ or one of its neighbours is embedded in that round.
Consequently, if $v$ remains unembedded after round $4\Delta$, then it was
active in at most $\Delta$ rounds, since each such round embeds a
different neighbour of $v$.

Every image chosen in round $i$ is adjacent to
$w_{i+1},\ldots,w_{4\Delta}$. Thus, at the beginning of round $i$, the
candidate set of every unembedded vertex contains $w_i$. Indeed, the
images of neighbours embedded in earlier rounds are adjacent to $w_i$,
while $w_i$ is adjacent to all later clique vertices. In particular, if a
vertex remains unembedded after round $4\Delta$, then in at least
$3\Delta$ rounds its candidate set has fewer than $2n$ vertices and
contains $w_i$. As the embedding proceeds, the list of images of the
embedded neighbours of a vertex changes, but it is always
a prefix of its final list. To capture all possible
obstructions, we extend these final lists to $\Delta$-tuples.

For a $\Delta$-tuple $\mathbf y=(y_1,\ldots,y_\Delta)$ of vertices of $G$
(allowing repetitions), the candidate sets corresponding to its prefixes
in round $i$ form a nested sequence
\[
 A_i(\varnothing)\supseteq A_i(y_1)\supseteq A_i(y_1,y_2)
          \supseteq\cdots\supseteq A_i(y_1,\ldots,y_\Delta).
\]
Since these sets are nested, all those of size less than $2n$
are contained in a single set of size less than $2n$.
Let $S_i(\mathbf y)$ be the largest such set, or the empty
set if none exists. We call $\mathbf y$ \emph{bad for $W$}
if $w_i\in S_i(\mathbf y)$ for at least $3\Delta$ indices $i$.
Let $\B(W)$ be the family of bad $\Delta$-tuples.
Note that $S_i(\mathbf y)$ depends on $W$ only through
$w_{i+1},\ldots,w_{4\Delta}$. Moreover, the family
$\B(W)$ depends only on $G$, $W$, $n$ and $\Delta$,
but not on the graph $H$ we wish to embed.

If a vertex $v$ remains unembedded after round $4\Delta$, every completion
of its final list to a $\Delta$-tuple is bad for $W$, i.e., if the list is of length $s$, there are $N^{\Delta-s}$ bad completions of it. Indeed, for any such
completion $\mathbf y$, the list of $v$ at the beginning of each round
is a prefix of $\mathbf y$. In each of the at least $3\Delta$ rounds in
which $v$ was not active, its candidate set is contained in
$S_i(\mathbf y)$ and contains $w_i$.

How many bad tuples can we tolerate? When embedding a vertex,
we have more than $n$ unused candidates, so we can afford to rule out
$n/\Delta$ choices for each unembedded neighbour. Working backwards
from the bad tuples to the empty list, we gain a factor of $n/\Delta$
for each of the $\Delta$ entries. This explains the threshold
$(n/\Delta)^\Delta$ in the next lemma.

\begin{lemma}\label{lem:embed}
If an $N$-vertex graph $G$ contains an ordered clique $W$ with $|\B(W)|<(n/\Delta)^\Delta$ and $N\geq n$,
then $G$ contains every graph on at most $n$ vertices with maximum degree
at most $\Delta$.
\end{lemma}
\begin{proof}

We call a list of length $s\le\Delta$ \emph{good} if it
has fewer than $(n/\Delta)^{\Delta-s}$ completions in
$\B(W)$. The empty list is good by assumption. With
this definition, for every good list of length $s<\Delta$,
fewer than $n/\Delta$ choices of the next entry make
the extended list not good. Indeed, each such choice
accounts for at least $(n/\Delta)^{\Delta-s-1}$ bad
completions, and different choices give disjoint sets
of completions.

Run the embedding, choosing images so that the list of every
unembedded vertex stays good. Suppose we are about to embed $v\in I_i$.
Each still unembedded neighbour of $v$ has a good list of length less
than $\Delta$, since $v$ has not yet been embedded. Thus fewer than
$n/\Delta$ choices for the image of $v$ would make this list not good. As
$v$ has at most $\Delta$ neighbours, fewer than $n$ choices are forbidden
in this way. Fewer than $n$ vertices of $G$ have already been used,
whereas $v$ has at least $2n$ candidates. Hence we can choose an unused
image such that all lists of unembedded vertices remain good.

If a vertex remained unembedded after round $4\Delta$ with a list of
length $s$, all its $N^{\Delta-s}\ge(n/\Delta)^{\Delta-s}$ completions
would be bad for $W$, contrary to the goodness of its list. Thus every vertex is embedded. Since each $I_i$ is
independent, the endpoints of every edge of $H$ are
embedded in different rounds, and therefore the image of the
later endpoint is chosen adjacent to that of the earlier one.
\end{proof}

\subsubsection*{Finding a good clique}\label{sec:clique}

It remains to find an ordered clique $W$ with fewer than
$(n/\Delta)^\Delta$ bad $\Delta$-tuples. We first bound the number of
ordered cliques for which a fixed tuple is bad.

\begin{lemma}\label{lem:count}
For any fixed $\Delta$-tuple $\mathbf y$ of vertices of $G$, the number of
ordered $4\Delta$-cliques $W$ for which $\mathbf y$ is bad is at most
\[
                  \binom{4\Delta}{\Delta}(2n)^{3\Delta}N^\Delta.
\]
\end{lemma}
\begin{proof}
Fix $3\Delta$ indices $i$ for which $w_i\in S_i(\mathbf y)$ is required,
and choose the vertices of $W$ in the order
$w_{4\Delta},w_{4\Delta-1},\ldots,w_1$. When $w_i$ is chosen, the later
vertices already determine the set $S_i(\mathbf y)$. Thus at each of the
prescribed indices there are at most $2n$ choices for $w_i$, and at each
of the remaining $\Delta$ indices there are at most $N$ choices. This
gives at most $(2n)^{3\Delta}N^\Delta$ ordered cliques. Summing over the
$\binom{4\Delta}{\Delta}$ choices of indices proves the lemma.
\end{proof}

\begin{lemma}\label{lem:goodclique}
If $G$ contains at least $2n^{2\Delta}N^{2\Delta}$ cliques of order
$4\Delta$, then some ordered clique $W$ in $G$ satisfies
$|\B(W)|<(n/\Delta)^\Delta$.
\end{lemma}
\begin{proof}
Let $\mathcal K$ be the family
of ordered $4\Delta$-cliques in $G$. If $|\B(W)|\ge(n/\Delta)^\Delta$ for
every $W\in\mathcal K$, then counting pairs $(W,\mathbf y)$ with
$W\in\mathcal K$ and $\mathbf y\in\B(W)$ and using \cref{lem:count}, we
obtain
\[
    |\mathcal K|\left(\frac n\Delta\right)^\Delta
       \le \binom{4\Delta}{\Delta}(2n)^{3\Delta}N^{2\Delta}.
\]
Dividing by $(4\Delta)!\,(n/\Delta)^\Delta$, the number of cliques of
order $4\Delta$ is at most
\[
     \frac{(8\Delta)^\Delta}{\Delta!\,(3\Delta)!}\,n^{2\Delta}N^{2\Delta}
     <2n^{2\Delta}N^{2\Delta},
\]
where we used
$(3\Delta)!>(2\Delta)^\Delta(2\Delta)!\ge(8\Delta)^\Delta/2$.
This contradicts the hypothesis.
\end{proof}


\begin{proof}[Proof of \cref{thm:cliques}]
By \cref{lem:goodclique}, some ordered
clique $W$ in $G$ has $|\B(W)|<(n/\Delta)^\Delta$, and the result follows
from \cref{lem:embed}.
\end{proof}

\subsection{Punching holes in cliques}\label{sec:inducedembedding}

We now prove the induced analogue of \cref{thm:cliques},
which we restate for the convenience of the reader. Our proof uses an edge-by-edge counting argument reminiscent
of the proof by N. Alon of Theorem~4.10 in~\cite{KS}.

\thminducedcliques*

\begin{proof}
Throughout this proof, by a copy of a labelled graph $\Gamma$ we mean
a labelled induced copy of $\Gamma$ in $G$ all of whose edges
belong to $R$. We denote the number of such copies by
$M(\Gamma)$. We first estimate how many copies we can lose
by punching a single hole. We claim that for every
$uv\in E(\Gamma)$,
\[
   M(\Gamma)-M(\Gamma-uv)
   \le 2\beta\bigl(M(\Gamma-u)+M(\Gamma-v)\bigr).
\]
To compare $M(\Gamma)$ and $M(\Gamma-uv)$, we go over all
copies of $\Gamma-\{u,v\}$ and count, for each of them, the
number of ways to extend it to a copy of $\Gamma$ and to a
copy of $\Gamma-uv$. Clearly, every copy of either graph is
counted exactly once.

Fix a copy of $\Gamma-\{u,v\}$. Let $X$ be the set of
vertices $x$ such that mapping $u$ to $x$ extends this
copy to a copy of $\Gamma-v$, and define $Y$ similarly with
the roles of $u$ and $v$ interchanged. For distinct $x\in X$
and $y\in Y$, it remains only to check whether $x$ and $y$
are adjacent in $R$ or nonadjacent in $G$. Thus there are
$e_R(X,Y)$ ways to extend our copy to $\Gamma$. To extend
it to $\Gamma-uv$, we need to choose an ordered pair of
distinct, nonadjacent vertices $(x,y)\in X\times Y$.
Of the $|X|\,|Y|$ ordered pairs, exactly $|X\cap Y|$ have
$x=y$, and $e_G(X,Y)$ satisfy $xy\in E(G)$. Hence the
number of such extensions is
\[
   |X|\,|Y|-|X\cap Y|-e_G(X,Y).
\]
Since $R$ is a subgraph of $G$, the difference between the
two numbers of extensions is at most
\[
   2e_G(X,Y)-|X|\,|Y|+|X\cap Y|
   \le 2\beta\sqrt{|X|\,|Y|}+|X\cap Y|
   \le 2\beta(|X|+|Y|),
\]
where we used jumbledness and the trivial bound $\beta\ge1/2$.
Summing over all copies of $\Gamma-\{u,v\}$, we observe that
summing $|X|$ counts every copy of $\Gamma-v$ exactly once,
while summing $|Y|$ counts every copy of $\Gamma-u$ exactly
once. This proves the claim.

Now fix an $n$-vertex graph $H$. We start with $F=K_{2n}$,
labelling $n$ of its vertices by the vertices of $H$ and
calling the remaining $n$ vertices \emph{spares}. We will
successively reduce the number of vertices of $F$, while
maintaining the property that the vertices labelled by
$V(H)$ span a supergraph of $H$ and all spare vertices
are universal. More precisely, we show that whenever
$F$ has at least one spare vertex, either we find the
desired induced copy of $H$, or we can replace $F$ by
a graph $F'$ with one fewer vertex, satisfying the same
properties and $M(F')\ge \frac{M(F)}{2\beta n^2}$.
Thus, if we do not find $H$, after $n$ steps we obtain
a graph on just $n$ vertices. We will show that this
is impossible, since the number of its copies would exceed $N^n$.

To perform one step of the reduction, start with the current graph
$F$ and delete, one by one, all edges between vertices labelled by
$V(H)$ which do not belong to $H$. If $G$ contains at least one copy of the resulting graph,
we are done, since the images of the vertices labelled by $V(H)$
induce a copy of $H$. Otherwise, after at most $n^2/2$ edge deletions,
the number of copies has changed from $M(F)$ to zero.
Hence some deletion decreases the number of copies
by at least $2M(F)/n^2$. Let $\Gamma$ be the
intermediate graph obtained from $F$ just before
this deletion, and let $uv$ be the edge being deleted.
By the inequality proved above,
\[
   \frac{2M(F)}{n^2}
   \le M(\Gamma)-M(\Gamma-uv)
   \le 2\beta\bigl(M(\Gamma-u)+M(\Gamma-v)\bigr).
\]
Interchanging $u$ and $v$ if necessary, we obtain
$M(\Gamma-u)\ge \frac{M(F)}{2\beta n^2}$.

Now delete $u$ from $\Gamma$ and give one of the spare vertices its
label; call the resulting graph $F'$. Since $F'$ is just a relabelling
of $\Gamma-u$, we have
$M(F')=M(\Gamma-u)\ge \frac{M(F)}{2\beta n^2}$.
Moreover, all edges of $H$ between the vertices other than $u$ have
been preserved, and the vertex now labelled $u$ is universal.
Thus the vertices labelled by $V(H)$ again span a supergraph of $H$,
although some previously punched holes may have been filled in.
The remaining spare vertices are still universal. We have therefore
completed one step of the reduction: $F'$ has one fewer vertex and
satisfies the same properties as $F$.

If none of the $n$ reduction steps finds an induced copy of $H$,
we obtain a graph $F$ on $n$ vertices. Since every $2n$-clique of
$R$ gives $(2n)!$ labelled copies of $K_{2n}$, our assumption and
the successive bounds give
\[
   M(F)\ge \frac{M(K_{2n})}{(2\beta n^2)^n}
   \ge \frac{(2n)!(4\beta N)^n}{(2\beta n^2)^n}
   \ge \left(\frac{8}{e^2}\right)^n N^n>N^n,
\]
where we used $(2n)!\ge (2n/e)^{2n}$. This is impossible, since
an $n$-vertex graph has at most $N^n$ labelled copies in $G$.
\end{proof}

\section{Applications to Ramsey Theory}\label{sec:apps}

In this section we apply our main theorem to several well-studied problems in Ramsey theory.

\subsection{Bounded degree graphs}\label{sec:deduce}

The first, almost immediate, corollary of \Cref{thm:cliques} is the resolution of the Ramsey problem on bounded degree graphs.
We use the following standard double-counting observation. 

\begin{lemma}\label{lem:supersaturation}
Let $N\ge R\ge q$ and let $\mathcal K$ be a family of $q$-element subsets
of an $N$-element set $V$. If every $R$-element subset of $V$ contains a
member of $\mathcal K$, then $|\mathcal K|\ge (N/R)^q$.
\end{lemma}
\begin{proof}
Every member of $\mathcal K$ is contained in $\binom{N-q}{R-q}$ subsets of
$V$ of size $R$. Thus
\[
 |\mathcal K|\ge \frac{\binom NR}{\binom{N-q}{R-q}}
       =\frac{\binom Nq}{\binom Rq}\ge \left(\frac NR\right)^q.\qedhere
\]
\end{proof}

\begin{proof}[Proof of \cref{thm:degree}]
Put $R=r_k(K_{4\Delta})$ and consider a $k$-colouring of $K_N$ with
$N\ge kR^2n$. Every $R$-vertex set contains a monochromatic
$4\Delta$-clique. By \cref{lem:supersaturation}, applied to the vertex
sets of the monochromatic $4\Delta$-cliques, some colour contains at
least
\[
    \frac1k\left(\frac NR\right)^{4\Delta}
       \ge k^{2\Delta-1}n^{2\Delta}N^{2\Delta}\ge2n^{2\Delta}N^{2\Delta}
\]
cliques of order $4\Delta$. Thus, by \cref{thm:cliques}, this colour
contains every graph on at most $n$ vertices with maximum degree at most
$\Delta$. Finally, using the standard estimate $r_k(K_q)\le k^{k(q-1)}$~\cite{ES},
we obtain $kR^2\le k^{8k\Delta}$. 
\end{proof}

\subsection{Graphs with a given number of edges}\label{sec:edges}
To prove our theorem, we observe that although a graph with $m$ edges
may have vertices of very large degree, we can reduce its
maximum degree to at most $\sqrt m$ by deleting at most
$\sqrt m$ vertices. We embed the deleted vertices into a
monochromatic clique $U$ and the remaining graph into its
common neighbourhood in the same colour.

\begin{proof}[Proof of \cref{thm:edges}]
Put $d=\lfloor\sqrt m\rfloor$, $n=2m$, $N=k^{13kd}n$ and $R=r_k(K_{5d})$.
Since $n<2(d+1)^2\le2^{3d}$, we have $N\le k^{16kd}\le k^{16k\sqrt m}$
so it suffices to consider a $k$-colouring of $K_N$.
Also, $R\le k^{5kd}$ gives $N\ge kR^{5/2}n$.

Every $R$-vertex set contains a monochromatic $5d$-clique. By
\cref{lem:supersaturation}, some colour class $G$ contains
at least $k^{-1}(N/R)^{5d}$ cliques of order $5d$. Averaging over the at
most $N^d$ cliques of order $d$, we find a $d$-clique $U$ contained in
at least
\[
    \frac{N^{4d}}{kR^{5d}}\ge2n^{2d}N^{2d}
\]
cliques of order $5d$ of the same colour. 
Deleting $U$ from these cliques gives as many
cliques of order $4d$ in $G[N_G(U)]$. As this graph has at most $N$
vertices, \cref{thm:cliques} implies that it contains every graph on
at most $n$ vertices with maximum degree at most $d$.

Now let $H$ be a graph with at most $m$ edges and no isolated
vertices. Successively delete from $H$ a vertex of maximum degree as long
as this degree exceeds $d$. At most $d$ vertices are deleted, since
otherwise at least $(d+1)^2>m$ edges would be removed. Embed the deleted
vertices into $U$ and the remaining graph, which has at most $2m=n$
vertices and maximum degree at most $d$, into $G[N_G(U)]$. This gives the required monochromatic
copy of $H$ in $G$. 
\end{proof}

\subsection{Off-diagonal Ramsey numbers}\label{sec:offdiag}

In the proof of \cref{thm:degree} the cliques of one colour came from
Ramsey's theorem. If a colouring has no blue copy of $F$, then we can use
the off-diagonal Ramsey number $r(K_{4\Delta},F)$ instead.

\begin{proof}[Proof of \cref{thm:offdiag}]
Put $R=r(K_{4\Delta},F)$ and $N=2nR^2$. Consider a red-blue colouring of
$K_N$ with no blue copy of $F$. Every $R$-vertex set contains a red
$4\Delta$-clique, so \cref{lem:supersaturation} gives at least
\[
    \left(\frac NR\right)^{4\Delta}
      =2^{2\Delta}n^{2\Delta}N^{2\Delta}\ge 2n^{2\Delta}N^{2\Delta}
\]
red cliques of order $4\Delta$. \Cref{thm:cliques} gives a red copy of
$H$. Finally, $r(K_{4\Delta},K_m)\le m^{4\Delta-1}$ by the standard bound
for clique Ramsey numbers. 
\end{proof}

\subsection{Induced Ramsey numbers}\label{sec:induced}

As in the proof of \cref{thm:degree}, our task reduces to
finding sufficiently many cliques in one colour. However this time,
the host graph instead of being complete is assumed to be pseudorandom.

\begin{proof}[Proof of \cref{thm:induced}]
Put $L=2\sqrt{\beta N}$. By \cref{thm:inducedcliques}, it
suffices to find $L^{2n}$ cliques of order $2n$ in one
colour. We use a counting version of the classical
Erd\H{o}s--Szekeres argument. As usual, we allow the
required clique size to depend on the colour.

Let $q_1,\ldots,q_k$ be positive integers and put
$m=\sum_{i=1}^k(q_i-1)$. We claim that if $U\subseteq V(G)$
satisfies
\[
   |U|+2\beta\ge (2k)^m(L+2\beta),
\]
then for some $i$, $G[U]$ contains at least $L^{q_i}$
cliques of order $q_i$ in colour $i$.

We induct on $m$. If some $q_i=1$, this follows from
$|U|\ge L$. Otherwise, let $X$ be the set of vertices
of degree less than $|U|/2-2\beta$ in $G[U]$.
Since
\[
   e_G(X,U)\le |X|(|U|/2-2\beta),
\]
jumbledness gives
$2\beta|X|\le\beta\sqrt{|X||U|}$, and hence
$|X|\le |U|/4$.

For each $v\in U\setminus X$, choose a most frequent
colour on the edges from $v$ to $U$. Some colour $i$
is chosen by at least
\[
   |U|/(2k)\ge (2k)^{m-1}L\ge q_i L
\]
vertices. Here we used $q_i\le m$, which holds since
all $q_j\ge2$ and $k\ge2$.

For each such $v$, its neighbourhood $U_v$ in colour
$i$ within $U$ has size at least $(|U|-4\beta)/(2k)$.
Thus
\[
   |U_v|+2\beta\ge \frac{|U|+2\beta}{2k}
   \ge (2k)^{m-1}(L+2\beta),
\]
so we can apply induction to $U_v$ with $q_i$ reduced
by one. If for some $v$ this gives the desired number
of cliques in another colour, we are done. Otherwise,
each such $v$ extends at least $L^{q_i-1}$ cliques
of order $q_i-1$ in colour $i$ to cliques of order
$q_i$. Since there are at least $q_iL$ choices for
$v$ and each clique of order $q_i$ is counted at most
$q_i$ times, we obtain at least $L^{q_i}$ such cliques,
proving the claim.

Taking $U=V(G)$ and all $q_i=2n$ now suffices, since
\[
   (2k)^{k(2n-1)}(L+2\beta)
   \le 4(2k)^{2kn-k}\sqrt{\beta N}\le N. \qedhere
\]
\end{proof}

\subsection{Hypergraphs of bounded degree}\label{sec:hyper}

\begin{proof}[Proof of \cref{thm:hyper}]
Put $d=2\Delta$ and $L=(d+1)^d$. We first show that if a
$3$-uniform hypergraph $G$ on $N\ge n$ vertices contains at least
\[
    2L^{3d}n^{2d}N^{2d}
\]
cliques of order $4d$, then it contains a copy of $H$.
Here and throughout this proof, by a clique we mean a complete
$3$-uniform subhypergraph.
To prove this, we adapt the proof of \cref{thm:cliques}.

Let $H'$ be the auxiliary graph on the vertex set of $H$ in which two
vertices are adjacent if they belong to a common edge of $H$. Note that
$H'$ has maximum degree at most $d$. Fix an ordered clique
$W=(w_1,\ldots,w_{4d})$ in $G$. We use the embedding procedure of
\cref{sec:embed} with $d$ in place of $\Delta$, taking neighbours and
independent sets in $H'$. Only the definition of candidate sets changes.

At the beginning of round $i$, a vertex $x$ is a candidate for an
unembedded vertex $v$ if, for every edge of $H$ containing $v$, mapping
$v$ to $x$, retaining the images of its embedded vertices and replacing
its other unembedded vertices by any distinct vertices of
$w_{i+1},\ldots,w_{4d}$ always gives an edge of $G$.
Thus, at the end of round $i$, we maintain the following property:
every edge of $H$, with its embedded vertices mapped to their images
and its unembedded vertices mapped to any distinct vertices of
$w_{i+1},\ldots,w_{4d}$, becomes an edge of $G$. This holds initially
since $W$ is a clique. Since each edge of $H$ meets $I_i$ in at most one
vertex, the definition of candidate sets ensures that the property is
preserved. In particular, all fully embedded edges are preserved.

Applying this property at the beginning of round $i$ shows that $w_i$
belongs to every candidate set. Consequently, just as in the graph case,
a vertex which is never embedded has in at least $3d$ rounds a candidate
set of size less than $2n$ containing $w_i$.

Fix a $d$-tuple $\mathbf y=(y_1,\ldots,y_d)$ of vertices of $G$ (allowing
repetitions). If the list of images of embedded neighbours of $v$ is a
prefix of $\mathbf y$, each edge containing $v$ imposes one of
$1+d+\binom d2$ possible conditions on its image: together with any two
distinct later clique vertices, with one specified entry $y_s$ and any
later clique vertex, or with two specified entries of $\mathbf y$, it
must form an edge of $G$. 
More explicitly, write
\[
A_0=\{x:\{x,w_j,w_\ell\}\in E(G)\text{ for all }i<j<\ell\},
\]
\[
A_s=\{x:\{x,y_s,w_j\}\in E(G)\text{ for all }j>i\},
\qquad
A_{s,t}=\{x:\{x,y_s,y_t\}\in E(G)\}.
\]
Thus each edge of \(H\) containing \(v\) contributes one set from the fixed family
\[
\{A_0\}\cup\{A_s:s\in[d]\}\cup\{A_{s,t}:1\le s<t\le d\},
\]
and the candidate set of \(v\) is the intersection of the sets contributed by its at most \(\Delta\) incident edges. The number
of such intersections is at most
\[
    \left(2+d+\tbinom d2\right)^\Delta\le(d+1)^d=L.
\]
Unlike in the graph case, these intersections need not be nested.
Let $S_i(\mathbf y)$ be the union of those of size less than $2n$.
By construction, $|S_i(\mathbf y)|<2Ln$ for every $i$ and every
$\mathbf y$. Moreover, $S_i(\mathbf y)$ depends on $W$ only through
$w_{i+1},\ldots,w_{4d}$.
As before, call $\mathbf y$ \emph{bad for $W$} if $w_i\in S_i(\mathbf y)$ for at
least $3d$ indices $i$, and let $\B(W)$ be the family of bad tuples.
If a vertex is never embedded, every completion of its final list to a
$d$-tuple is bad for $W$, since in each of the at least $3d$ inactive
rounds its candidate set contains $w_i$ and is contained in
$S_i(\mathbf y)$. Hence the proof of \cref{lem:embed}, with $d$ in place
of $\Delta$, shows that $H$ can be embedded whenever
$|\B(W)|<(n/d)^d$.

Since $S_i(\mathbf y)$ is determined by $\mathbf y$ and the later clique
vertices, the proof of \cref{lem:count} gives at most
$\binom{4d}{d}(2Ln)^{3d}N^d$ ordered cliques for which a fixed tuple is bad.
By the computation in the proof of \cref{lem:goodclique}, our assumption
on the number of cliques in $G$ guarantees an ordered clique $W$ with
$|\B(W)|<(n/d)^d$. This proves the assertion.

We now deduce the theorem from this assertion, using the same
double-counting argument as in the graph case. Put $R=r_k(K^{(3)}_{4d})$
and $N=kL^{3/2}R^2n$, and consider a $k$-colouring of $K^{(3)}_N$.
Every set of $R$ vertices contains a monochromatic $4d$-clique, and each
such clique is contained in $\binom{N-4d}{R-4d}$ sets of $R$ vertices.
Consequently, some colour class contains at least
\[
    \frac1k\frac{\binom NR}{\binom{N-4d}{R-4d}}
    \ge \frac1k\left(\frac NR\right)^{4d}
    =k^{2d-1}L^{3d}n^{2d}N^{2d}
      \ge 2L^{3d}n^{2d}N^{2d}
\]
cliques of order $4d$. Regarding this colour class as a $3$-uniform
hypergraph on $N$ vertices, we can apply the assertion just proved to
find a copy of $H$. The first inequality of the theorem follows
since $L^{3/2}=(2\Delta+1)^{3\Delta}\le(\Delta+1)^{6\Delta}$,
and the second follows from the Erd\H{o}s--Rado bound
$R\le2^{2^{O_k(\Delta)}}$~\cite{ER}.
\end{proof}

The argument extends to any uniformity $s\ge3$, taking
$d=(s-1)\Delta$ and requiring that partially embedded edges
can be completed using later clique vertices. For fixed
$s\ge4$ and $k$, this recovers the bound
$\operatorname{tw}_s(O_{s,k}(\Delta))n$ of~\cite{CFS09},
where $\operatorname{tw}_1(x)=x$ and
$\operatorname{tw}_{j+1}(x)=2^{\operatorname{tw}_j(x)}$.

\subsection{Ramsey multiplicity}\label{sec:multiplicity}

The proof of \cref{thm:cliques} gives not just one copy of $H$ but many,
as soon as $G$ has more cliques than needed.

\begin{lemma}\label{lem:manycopies}
Let $G$ be a graph on $N$ vertices and let $a,\Delta\ge1$ be integers. If
$G$ contains at least $2a^{2\Delta}N^{2\Delta}$ cliques of order
$4\Delta$, then every graph $H$ with $n\le a/2$ vertices and maximum
degree at most $\Delta$ has at least $(a/2)^n$ labelled copies in $G$.
\end{lemma}
\begin{proof}
We use $a$ in place of $n$ in the definitions of \cref{sec:degree}.
By \cref{lem:goodclique}, there is an ordered clique $W$ in $G$ with
fewer than $(a/\Delta)^\Delta$ bad tuples. Run the embedding procedure
from the proof of \cref{lem:embed}. Fix an ordering of the vertices of
$H$. In each round, choose the lexicographically first maximal independent
set of active vertices and embed its vertices in the fixed order.
Thus, at each step, the vertex to be embedded and the set of admissible
images are determined by the preceding choices.

Whenever a vertex is to be embedded, it has at least $2a$ candidates,
of which fewer than $a$ are excluded in order to keep the lists good
and fewer than $n\le a/2$ have already been used. Hence there are more
than $a/2$ admissible images, and the embedding succeeds regardless of
which of them we choose. At the first step where two runs of the
procedure differ, they assign different images to the same vertex of
$H$. Thus the resulting embeddings are distinct, and there are at
least $(a/2)^n$ labelled copies of $H$ in $G$.
\end{proof}

\begin{proof}[Proof of \cref{thm:multiplicity}]
Put $R=r_k(K_{4\Delta})$ and $a=\lfloor N/(kR^2)\rfloor$. The estimate
$r_k(K_q)\le k^{k(q-1)}$ gives $4kR^2\le k^{8k\Delta}\le N/n$, so
$a\ge 2n$ and $a/2\ge N/(4kR^2)\ge k^{-8k\Delta}N$. Consider a
$k$-colouring of $K_N$. Every $R$-vertex set contains a monochromatic
$4\Delta$-clique, so by \cref{lem:supersaturation} some colour class $G$
contains at least
\[
    \frac1k\left(\frac NR\right)^{4\Delta}
       \ge k^{2\Delta-1}a^{2\Delta}N^{2\Delta}\ge2a^{2\Delta}N^{2\Delta}
\]
cliques of order $4\Delta$, where we used $N\ge kR^2a$. By
\cref{lem:manycopies}, $H$ has at least
$(a/2)^n\ge(k^{-8k\Delta}N)^n$ embeddings into $G$, that is, labelled
copies in this colour. Dividing by the number of labelled copies of $H$
in $K_N$, which is at most $N^n$, and letting $N\to\infty$ gives
$c_{H,k}\ge k^{-8k\Delta n}$. For fixed $k$, this is best possible up to
a constant in the exponent when $e(H)=\Theta(\Delta n)$, since a random
colouring gives $c_{H,k}\le k^{1-e(H)}$.

For a graph $H$ with $m$ edges, the proof is even more straightforward. We may assume that there are no isolated
vertices, since they do not affect the multiplicity constant. By
supersaturation (the same double counting as in
\cref{lem:supersaturation}, applied to the vertex sets of copies of
$H$), we have $c_{H,k}\ge r_k(H)^{-|V(H)|}$. Thus
\cref{thm:edges} and $|V(H)|\le2m$ give
\[
       c_{H,k}\ge k^{-32k m^{3/2}}.
\]
This proves the conjecture in~\cite{CFS20} and matches the construction
in~\cite{CFSsurvey,CFS20}. Indeed, let
$H$ consist of a clique of order $t=\lfloor\sqrt m\rfloor$ with a path
of $m-\binom t2$ edges attached to one of its vertices. For large $m$,
blow up a red-blue colouring of $K_{r_2(K_t)-1}$ with no monochromatic
$K_t$ into equal classes, colouring all edges within classes green. All
monochromatic copies of $H$ are green and lie within a single class, so
\[
     c_{H,k}\le c_{H,3}\le (r_2(K_t)-1)^{1-|V(H)|}
                 =2^{-\Omega(m^{3/2})} \qquad (k\ge3),
\]
where we used $r_2(K_t)=2^{\Theta(t)}$ and $|V(H)|\ge m/2$.
\end{proof}

\subsection{Two graphs with given numbers of edges}\label{sec:twoedges}

Here we combine \cref{thm:offdiag} with the idea of
\cref{sec:edges}: the few vertices of large degree are treated
separately.

\begin{proof}[Proof of \cref{thm:twoedges}]
Put $d=\lfloor\sqrt t\rfloor$. As in the proof of
\cref{thm:edges}, deleting at most $d$ vertices from $H$ leaves
a graph $H'$ of maximum degree at most $d$.

Adding a vertex to a graph $J$ increases its Ramsey number against
$K_{2m}$ by at most a factor $2m$. Indeed, every graph on $2mL$ vertices with
independence number less than $2m$ has a vertex of degree at least $L$;
otherwise it has an independent set of size $2m$. Taking
$L=r(J,K_{2m})$, we embed $J$ in the neighbourhood of such a vertex.
Repeating this for the
vertices deleted from $H$, and using \cref{thm:offdiag}, gives
\begin{eqnarray*}
 r(H,F)&\le& r(H,K_{2m})\le (2m)^d\, r(H',K_{2m})
       \le 2(2m)^d|V(H')|\,(2m)^{8d-2}\\
        &\le& 4t\,(2m)^{9d-2}
        \le (2m)^{13\sqrt t},
\end{eqnarray*}
where we used $|V(H')|\le 2t$ and $4t\le 2^{4\sqrt t}$. 
\end{proof}

\subsection{Unbalanced colourings}\label{sec:unbalanced}

\begin{proof}[Proof of \cref{thm:unbalanced}]
Call the sparser colour red. Put $d=\Delta$ in the bounded-degree
case and $d=\lfloor\sqrt m\rfloor$, $n=2m$ in the few-edge case.
In both cases, as in the proof of \cref{thm:edges}, deleting at most
$d$ vertices from $H$ leaves a graph of maximum degree at most $d$.

Suppose first that $\varepsilon d>1/16$ and put
$L=\lceil 2^{C_0\varepsilon d\log(1/\varepsilon)}\rceil$, where
$C_0$ is an absolute constant to be chosen. Taking $C$ sufficiently
large in terms of $C_0$, we have $N\ge4nL^{5/2}$.
The expected red density of a random $L$-vertex subset of $K_N$ is at
most $\varepsilon$, so by Markov's inequality at least half of these
subsets have red density at most $2\varepsilon$.
In each such subset the sparser colour has density at most
$\min\{2\varepsilon,1/2\}$. For sufficiently large $C_0$, the theorem
of Erd\H{o}s and Szemer\'edi~\cite{ES72} thus guarantees a monochromatic
$5d$-clique in each such subset (note that $L\ge1/\varepsilon$).
Double counting as in \cref{lem:supersaturation} shows that
some colour contains at least $\frac14(N/L)^{5d}$ such cliques.

Averaging over the cliques of order $d$ as in the proof of
\cref{thm:edges}, we find a monochromatic $d$-clique $U$ whose
common neighbourhood in this colour contains at least
\[
    \frac{N^{4d}}{4L^{5d}}\ge 2n^{2d}N^{2d}
\]
cliques of order $4d$. By \cref{thm:cliques}, this common neighbourhood
contains every graph on at most $n$ vertices of maximum degree at most $d$.
Embedding the deleted vertices of $H$ in $U$ gives the desired
monochromatic copy.

Finally, if $\varepsilon d\le1/16$, at least $N/2$ vertices have
red degree at most $2\varepsilon N$. Since $H$ is $2d$-degenerate
(place the deleted vertices first), we can greedily embed $H$
in blue among these vertices. Indeed, at each step at most
$4d\varepsilon N\le N/4$ vertices are forbidden by the previously
embedded neighbours and fewer than $n\le N/4$ vertices have
already been used.
\end{proof}

The dependence on $\varepsilon$ in the exponent is best possible, already
for complete graphs. The example of Erd\H{o}s and Szemer\'edi~\cite{ES72}
consists of the disjoint union of $\lceil 1/\varepsilon\rceil$ equal-sized
copies of a random graph of density $1-\sqrt\varepsilon$. Its density is
at most $\varepsilon$, and both its clique and independence numbers are
$O(\log N/(\varepsilon\log(1/\varepsilon)))$. Thus, for fixed
$\varepsilon$ and sufficiently large $\Delta$, a monochromatic
$K_{\Delta+1}$ need not exist when
$N=2^{c\varepsilon\log(1/\varepsilon)\Delta}$ for a small
absolute constant $c$. This shows the optimality of the exponent.

The proof also extends to more colours. If $k\ge3$ and one colour has
density at least $1-\varepsilon$ in a $k$-colouring of $K_N$, then, using
a multicolour variant of the Erd\H{o}s--Szemer\'edi theorem, one obtains a
monochromatic copy of every $n$-vertex graph of maximum degree $\Delta$
provided
$N\ge Cn\,(k-1)^{8(k-1)\Delta}(k/\varepsilon)^{C\varepsilon\Delta}$. For
small $\varepsilon$ this is essentially the bound of \cref{thm:degree} for
$k-1$ colours. We omit the details.

\section{Dependent random choice vs many cliques}\label{sec:DRC}
Our embedding method has strong similarities with dependent random
choice arguments (see~\cite{FS11}). In these arguments we choose $u_1,\ldots,u_t$
independently and uniformly from an $N$-vertex graph $G$ and define
$U=N_G(u_1,\ldots,u_t)$. Then for every fixed $S\subseteq V(G)$,
\[
    \Prob(S\subseteq U)=\left(\frac{|N_G(S)|}{N}\right)^t.
\]
Thus sets with few common neighbours are unlikely to lie in $U$.
For bipartite graphs, one can embed one part in a suitable $U$ and
then the other part in the appropriate common neighbourhoods. For
general graphs, however, one needs a more involved approach.

In the earlier multicolour approach of Fox and Sudakov~\cite[Theorems~4.1 and~4.3]{FS},
dependent random choice is applied repeatedly to construct nested sets
with suitable common-neighbourhood properties. In the worst case this
requires order $\Delta$ iterations, each involving order $\Delta$ random
choices, leading to a quadratic dependence on $\Delta$ in the exponent.
The nested sets, used for embedding, are prepared in advance to support the vertices assigned to them. On the other hand, in our method the embedding is adaptive: in each round we embed vertices selected among those with sufficiently many candidates.

Similar to the dependent random choice arguments, we also use nested sets. For an ordered clique
$W=(w_1,\ldots,w_{4\Delta})$, put $U_i=N_G(w_{i+1},\ldots,w_{4\Delta})$, noting that
$U_0\subseteq U_1\subseteq\cdots\subseteq U_{4\Delta}=V(G)$.
The embedding proceeds forward, using $U_i$ in round $i$. Related
nested constructions were used in~\cite[Section~8.2]{FS11} to embed
$1$-subdivisions of graphs with few edges. There the original vertices
are embedded in decreasing order of degree, whereas in our arguments the vertices embedded in each round are selected according
to their current candidate sets.

Why require $W$ to be a clique? We have $w_i\in U_i$, and every image
chosen before round $i$ lies in $U_{i-1}\subseteq N_G(w_i)$. Hence
$w_i$ belongs to every candidate set in round $i$. Each clique vertex
thus plays two roles: it helps define the smaller sets $U_j$ and also
detects small candidate sets in its own round. If the embedding fails,
some vertex has fewer than $2n$ candidates in at least $3\Delta$
rounds. For a fixed completion $\mathbf y$ of its list of neighbour
images, the small candidate sets arising from prefixes of $\mathbf y$
are all contained in one set $S_i(\mathbf y)$ of size less than $2n$.
Thus $w_i\in S_i(\mathbf y)$ in each of these rounds. Crucially,
$S_i(\mathbf y)$ depends only on $w_{i+1},\ldots,w_{4\Delta}$.

This permits us to count ordered cliques backwards. For any fixed
$\mathbf y$ and any prescribed $3\Delta$ indices, there are fewer than
$2n$ choices for $w_i$ at each of those indices, rather than $N$.
The resulting saving is of order $(n/N)^{3\Delta}$, up to a factor
depending only on $\Delta$. Summing over the $N^\Delta$ possible lists
and comparing with the threshold $(n/\Delta)^\Delta$ for the number
of bad tuples in the embedding lemma leaves a factor of order
$(n/N)^{2\Delta}$.

There is an equivalent probabilistic interpretation. Choose the
$4\Delta$ vertices independently and uniformly, expose them backwards,
and only afterwards condition on their forming a clique. Before this
conditioning, each required inclusion $w_i\in S_i(\mathbf y)$ has
conditional probability at most $2n/N$. If $\rho$ is the probability
that the chosen sequence forms a clique, conditioning costs a factor
at most $1/\rho$. Thus, up to factors depending only on $\Delta$, the
relevant quantity is
\[
    \frac{1}{\rho}\left(\frac{n}{N}\right)^{2\Delta},
\]
which explains the role of the number of cliques in
\cref{thm:cliques}. The proof itself counts ordered cliques directly.
Keeping partial lists with few bad completions in
\cref{lem:embed} is somewhat similar to the ordered version of the embedding argument
in~\cite[Lemma~6.4]{FS11}.

\section{Concluding remarks}\label{sec:concluding}

In this paper we introduced new methods for embedding sparse graphs.
We showed how these methods resolve
several well-studied problems in Ramsey theory, concerning
bounded-degree graphs, graphs with a given number of edges, induced Ramsey numbers,
off-diagonal Ramsey numbers, hypergraphs, Ramsey multiplicity
and unbalanced colourings.

We expect our method to have many further applications. One such application concerns the celebrated Burr--Erd\H{o}s conjecture, which asserted that for every fixed $d$, the Ramsey numbers of $n$-vertex $d$-degenerate graphs grow linearly with $n$. This longstanding conjecture was resolved in a remarkable breakthrough by Lee~\cite{Lee}, whose proof gave a double-exponential dependence on $d$. Combining a variant of our argument with Lee's embedding technique, one can obtain a quantitative improvement: every $d$-degenerate graph $H$ on $n$ vertices satisfies $r(H)\le 2^{O(d^2)}n$ for sufficiently large $n$. It would be very interesting to improve this further to $r(H)\le 2^{O(d)}n$, which would be best possible up to the constant in the exponent.

A very natural question is how sparse the host graph in
\Cref{thm:degree} can be. Recall that the \emph{$k$-colour
size-Ramsey number} of a graph $H$, denoted by $\hat r_k(H)$,
is the minimum number of edges in a graph $G$ such that every
$k$-colouring of its edges contains a monochromatic copy of $H$.
Here we can ask for considerably more. What is the minimum
number of edges in a graph $G$ such that in every $k$-colouring
of its edges, a single colour contains all $n$-vertex graphs
with maximum degree at most $\Delta$?
In forthcoming work, the first author together with Cini, Eliáš, Nenadov and Petrova obtained an answer to this question
up to a subpolynomial factor. Using a variant of the embedding
method developed in this paper, they show that for fixed
$k\geq 2$ and $\Delta\geq 3$, one can replace the complete
graph in \Cref{thm:degree} by a graph with only
$n^{2-2/\Delta+o(1)}$ edges. Remarkably, this exponent is best
possible even without colours, as any graph containing all
$n$-vertex graphs with maximum degree at most $\Delta$ must
already have $\Omega(n^{2-2/\Delta})$ edges.

The proof of \cref{thm:cliques} is algorithmic: finding a clique as in
\cref{lem:goodclique} by exhaustive search and then embedding $H$ greedily
gives a monochromatic copy of $H$ in time $N^{O(\Delta)}$, which is
polynomial only for fixed $\Delta$. The search can be avoided using
randomness. Choose the clique by a random version of the
Erd\H{o}s--Szekeres argument, in which each new vertex is picked uniformly
at random from the current set, and embed $H$ in rounds as in
\cref{sec:embed}, choosing each image uniformly at random among the
candidates. For example, one can show that for $N\ge2k^{8k\Delta}n^{1+1/(2\Delta)}$
this finds a monochromatic copy of $H$ with probability at least $1/2$, in
time $O(\Delta N(n+k))$.

\medskip
\noindent
\textbf{AI statement.} A first version of \cref{thm:degree} was produced by GPT~6.2 Astra, with a
considerably more complicated analysis. We then substantially simplified
the proof to its current form, and in particular isolated
\cref{thm:cliques} as a standalone result. We used it to derive the other
results of this paper, using GPT to fill in some details of the proofs we had in
mind. We also used Claude Fable~5.2 and GPT~6.2 Astra for checking and
streamlining proofs, drafting parts of the exposition, finding references,
typesetting and proofreading. The remarks on degenerate graphs and on the
randomised algorithm in \cref{sec:concluding} were checked with the
help of Claude Fable~5.2. The first author gratefully acknowledges OpenAI
for providing access to ChatGPT through the ChatGPT for Academic
Researchers program.

\end{document}